\documentclass[11pt]{amsart}

\usepackage[margin=1.1in]{geometry}
\usepackage{amsmath,amssymb,amsthm}
\usepackage{enumitem}
\usepackage{xcolor}
\usepackage[colorlinks=true,linkcolor=blue!50!black,citecolor=green!35!black,urlcolor=blue!50!black]{hyperref}

\newtheorem{theorem}{Theorem}[section]
\newtheorem{proposition}[theorem]{Proposition}
\newtheorem{lemma}[theorem]{Lemma}

\theoremstyle{definition}
\newtheorem{definition}[theorem]{Definition}
\theoremstyle{remark}

\numberwithin{equation}{section}

\newcommand{\Hn}{\mathbb{H}^n}
\newcommand{\R}{\mathbb{R}}
\newcommand{\C}{\mathbb{C}}
\newcommand{\cL}{\mathcal{L}}

\newcommand{\eps}{\varepsilon}

\renewcommand{\Im}{\operatorname{Im}}
\newcommand{\dd}{\,\mathrm{d}}
\newcommand{\supp}{\operatorname{supp}}
\newcommand{\dist}{\operatorname{dist}}

\begin{document}

\title[The fractional Calder\'on problem on the Heisenberg group]{The
fractional Calder\'on problem\\ for the Heisenberg sub-Laplacian}

\author{Nurlan S. Dairbekov}
\thanks{This research is funded by the Science Committee of the
  Ministry of Science and Higher Education of the Republic of
Kazakhstan (Grant No. BR28713025).}
\address{Narxoz University, Almaty (Kazakhstan)}
\email{nurlan.dairbekov@narxoz.kz}


\begin{abstract}
  Let $\cL$ be the sub-Laplacian on the Heisenberg group $\Hn$,
  $0<s<1$, and $\Omega\subset\Hn$ a bounded
  open set. We prove that the exterior Dirichlet-to-Neumann map for
  the fractional Schr\"odinger equation $((-\cL)^s+q)u=0$ in $\Omega$
  determines a bounded real potential $q$ whenever zero is not a
  Dirichlet eigenvalue. The exterior data and measurements may be
  restricted to arbitrary non-empty open subsets of the exterior. The
  key step is an
  antilocality property of
  $(-\cL)^s$: if a function $w$ in its form domain and $(-\cL)^sw$
  both vanish on a non-empty open set, then $w$ vanishes identically. Its proof
  combines Gaussian bounds for the heat kernel with a spectral
  inequality between $-\cL$ and the
  central derivative, which makes the heat flow real-analytic.
\end{abstract}

\maketitle

\section{Introduction}\label{sec:intro}

Let $\Hn\cong\R^{2n+1}$ be the Heisenberg group with coordinates
$(x,y,t)$ and left-invariant
horizontal vector fields
\begin{equation}\label{eq:frame}
  X_j=\partial_{x_j}+2y_j\partial_t,\qquad
  Y_j=\partial_{y_j}-2x_j\partial_t,\qquad j=1,\dots,n,
\end{equation}
and let $\cL=\sum_{j=1}^n(X_j^2+Y_j^2)$ be the sub-Laplacian. It is
essentially self-adjoint and
non-positive on $C_0^\infty(\Hn)\subset L^2(\Hn)$, so for $0<s<1$ the
fractional power $(-\cL)^s$ is
defined by the spectral theorem on the whole group. Section~\ref{sec:powers}
gives its domain and its heat-semigroup representation.

Let $\Omega\subset\Hn$ be a bounded open set,
$\Omega_e=\Hn\setminus\overline\Omega$ its exterior, and
$q\in L^\infty(\Omega)$ real-valued. We consider the exterior problem
\[
  ((-\cL)^s+q)u=0\quad\text{in }\Omega,\qquad u=f\quad\text{in }\Omega_e,
\]
and its Dirichlet-to-Neumann (DN) map
$\Lambda_q^sf=(-\cL)^su|_{\Omega_e}$, both defined weakly in
Section~\ref{sec:setting}. For the fractional Laplacian on $\R^d$
this problem was introduced by
Ghosh, Salo and Uhlmann \cite{GSU20}, who proved uniqueness from
partial exterior data by
combining the antilocality of $(-\Delta)^s$ with a Runge
approximation argument. Our main result
is the analogue for the sub-Laplacian.

\begin{theorem}\label{thm:fractional}
  Let $n\ge1$, $0<s<1$, and let $\Omega\subset\Hn$ be a bounded open set.
  Suppose $q_1,q_2\in L^\infty(\Omega)$ are real-valued and zero is not
  a Dirichlet eigenvalue of $(-\cL)^s+q_j$ for $j=1,2$.
  Let $W_1,W_2\subset\Omega_e$ be non-empty open sets. If
  $\Lambda^s_{q_1}f|_{W_2}=\Lambda^s_{q_2}f|_{W_2}$ for all $f\in
  C_0^\infty(W_1)$, then $q_1=q_2$ almost everywhere in $\Omega$.
\end{theorem}

The result holds for disconnected sets $\Omega$ and arbitrary boundaries.
The proof follows \cite{GSU20}, using the antilocality of $(-\cL)^s$
proved in Theorem~\ref{thm:antilocal}.

The author studied the Calder\'on problem for the local operator $-\cL+q$
in \cite{Dai26}. Uniqueness for general bounded real potentials in the local
problem remains open. The corresponding Runge argument would need
weak unique continuation for $-\cL+q$, and
this fails in general for
sums of squares with smooth potentials \cite{Bah86,GL90}.
Antilocality, by contrast, is a property of
$(-\cL)^s$ alone. We prove it by showing that the heat flow
$e^{\tau\cL}w$ vanishes on the open set
and is real-analytic. Real-analyticity is not automatic, since $\cL$
is not elliptic; it follows
from the spectral inequality $|D_t|\le(4n)^{-1}(-\cL)$
(Lemma~\ref{lem:landau}), which bounds the
elliptic operator $\cL+\partial_t^2$ by a function of $\cL$.

\subsection*{Organization}
Section~\ref{sec:prelim} collects the facts about $\Hn$ that we use.
Section~\ref{sec:setting} sets up
the exterior problem and the DN map, Section~\ref{sec:antilocal}
proves antilocality, and
Section~\ref{sec:proof} proves Runge approximation and
Theorem~\ref{thm:fractional}.

\section{Preliminaries}\label{sec:prelim}

\subsection{The Heisenberg group}
The group law on $\Hn=\R^n_x\times\R^n_y\times\R_t$ is
$(x,y,t)\cdot(x',y',t')=(x+x',y+y',t+t'+2(y\cdot x'-x\cdot y'))$; the
fields \eqref{eq:frame}
are left-invariant, Lebesgue measure is the Haar measure, and
\[
  [X_j,Y_k]=-4\delta_{jk}\partial_t,\qquad [X_j,X_k]=[Y_j,Y_k]=0 .
\]
In particular $\partial_t$ is central. We identify $(x,y)$ with
$z=x+iy\in\C^n$ and put
$Z_j=\tfrac12(X_j-iY_j)=\partial_{z_j}+i\bar z_j\partial_t$ and $\bar
Z_j=\tfrac12(X_j+iY_j)=\partial_{\bar z_j}-iz_j\partial_t$.

\begin{lemma}\label{lem:identities}
  For $j=1,\dots,n$,
  \begin{equation}\label{eq:LZ}
    X_j^2+Y_j^2=4Z_j\bar Z_j+4i\partial_t=4\bar Z_jZ_j-4i\partial_t .
  \end{equation}
\end{lemma}

\begin{proof}
  Since $y_j+ix_j=i\bar z_j$ and $y_j-ix_j=-iz_j$, the
  formulas for $Z_j$ and $\bar Z_j$
  follow from \eqref{eq:frame}. Moreover
  $4Z_j\bar
  Z_j=(X_j-iY_j)(X_j+iY_j)=X_j^2+Y_j^2+i[X_j,Y_j]=X_j^2+Y_j^2-4i\partial_t$ and
  $4\bar Z_jZ_j=X_j^2+Y_j^2-i[X_j,Y_j]=X_j^2+Y_j^2+4i\partial_t$.
\end{proof}

\subsection{Vertical Fourier analysis}\label{sec:vertical}
Let $A$ and $D_t$ denote the self-adjoint closures of $-\cL$ and
$-i\partial_t$ on $C_0^\infty(\Hn)$, respectively. We take the
unitary Fourier transform in the central variable $t$ alone,
\[
  \widehat u(z,\lambda)=(2\pi)^{-1/2}
  \int_\R e^{-it\lambda}u(z,t)\dd t .
\]
Thus $D_t$ has Fourier multiplier $\lambda$, and its absolute value
$|D_t|=(D_t^2)^{1/2}$ has multiplier $|\lambda|$.
At a fixed frequency $\lambda$ the fields $X_j,Y_j$ act on the
$z=(x,y)$ variables as
\[
  X_j^\lambda=\partial_{x_j}+2i\lambda y_j,\qquad
  Y_j^\lambda=\partial_{y_j}-2i\lambda x_j.
\]
In particular $\widehat{Au}(\cdot,\lambda)=A_\lambda\widehat u(\cdot,\lambda)$
for $u\in C_0^\infty(\Hn)$, where
$A_\lambda=-\sum_{j=1}^n\big((X_j^\lambda)^2+(Y_j^\lambda)^2\big)$.

Two self-adjoint operators \emph{strongly commute} if all their spectral
projections commute. To see this for $A$ and $D_t$, let
$U_h=e^{ihD_t}$, so that $U_hu(z,t)=u(z,t+h)$. The translations $U_h$
preserve $C_0^\infty(\Hn)$ and commute with $-\cL$ there, since its
coefficients are independent of $t$. Taking closures gives
$U_h A U_h^{-1}=A$. Thus each spectral projection of $A$ commutes with
every $U_h$ and hence with the spectral projections of $D_t$, the
generator of this unitary group.

Write $\R_+=\{r\in\R:r\ge0\}$. By the joint spectral theorem
\cite[\S5.5, Thm.~5.21]{Sch12}, the pair
$(A,D_t)$ has a unique projection-valued measure $P$ on
$\R_+\times\R$ such that
\[
  P(I\times J)=E_A(I)E_{D_t}(J)
\]
for Borel sets $I\subset\R_+$ and $J\subset\R$, where $E_A$ and
$E_{D_t}$ are the spectral measures of $A$ and $D_t$, respectively.
In the joint spectral variables
$(\mu,\lambda)$, the operators are given on their respective domains by
\[
  A=\int_{\R_+\times\R}\mu\,P(\dd\mu,\dd\lambda),
  \qquad
  D_t=\int_{\R_+\times\R}\lambda\,P(\dd\mu,\dd\lambda).
\]

\begin{lemma}\label{lem:landau}
  The joint spectral measure $P$ of $(A,D_t)$ is supported in
  $C=\{(\mu,\lambda):\mu\ge4n|\lambda|\}$. Equivalently,
  \[
    P\bigl(\{(\mu,\lambda)\in\R^2:0\le\mu<4n|\lambda|\}\bigr)=0 .
  \]
\end{lemma}

\begin{proof}
  Fix $\lambda\in\R$ and $w\in C_0^\infty(\R^{2n})$. Set
  \[
    Z_j^\lambda=\tfrac12(X_j^\lambda-iY_j^\lambda)
    =\partial_{z_j}-\lambda\bar z_j,\qquad
    \bar Z_j^\lambda=\tfrac12(X_j^\lambda+iY_j^\lambda)
    =\partial_{\bar z_j}+\lambda z_j .
  \]
  Integration by parts in $z$ gives $(Z_j^\lambda)^*=-\bar Z_j^\lambda$
  as a formal adjoint. Applying \eqref{eq:LZ} with $\partial_t=i\lambda$
  gives two expressions for the same energy. With inner products and
  norms in $L^2(\R^{2n})$, these read
  \[
    \begin{aligned}
      \big\langle-((X_j^\lambda)^2+(Y_j^\lambda)^2)w,w\big\rangle
      &=4\|\bar Z_j^\lambda w\|^2+4\lambda\|w\|^2\\
      &=4\|Z_j^\lambda w\|^2-4\lambda\|w\|^2 .
    \end{aligned}
  \]
  For $\lambda\ge0$ the first expression is at least
  $4\lambda\|w\|^2$. For $\lambda<0$ the second is at least
  $-4\lambda\|w\|^2$. Summing over $j$ gives
  $\langle A_\lambda w,w\rangle\ge4n|\lambda|\|w\|^2$.

  Now take $w=\widehat u(\cdot,\lambda)$ with $u\in C_0^\infty(\Hn)$
  and integrate in $\lambda$. Plancherel's theorem yields
  \[
    \|A^{1/2}u\|_2^2=\langle Au,u\rangle
    \ge 4n\int_\R |\lambda|\,
    \|\widehat u(\cdot,\lambda)\|_{L^2(\R^{2n})}^2\dd\lambda
    =4n\big\| |D_t|^{1/2}u\big\|_2^2 .
  \]
  Since $C_0^\infty(\Hn)$ is a core for $A$, it is dense in
  $\operatorname{Dom}(A^{1/2})$ for the norm
  $(\|u\|_2^2+\|A^{1/2}u\|_2^2)^{1/2}$. The estimate applied to
  differences and the closedness of $|D_t|^{1/2}$ extend it to this
  whole form domain.

  To deduce the support assertion, write
  $\{(\mu,\lambda)\in\R^2:0\le\mu<4n|\lambda|\}$
  as the increasing union of the bounded sets
  \[
    S_m=\{0\le\mu\le m,\ |\lambda|\le m,\ 4n|\lambda|-\mu\ge1/m\},
    \qquad m=1,2,\ldots .
  \]
  For $u\in L^2(\Hn)$, let $\rho_u$ be its joint spectral measure,
  given by $\rho_u(B)=\|P(B)u\|_2^2$ for Borel sets $B\subset\R_+\times\R$.
  For any $f\in L^2(\Hn)$ put $v=P(S_m)f$. Then $\rho_v$ is concentrated
  on $S_m$, so both form energies are finite.
  The preceding inequality and the joint spectral theorem give
  \[
    0\le \|A^{1/2}v\|_2^2-4n\big\| |D_t|^{1/2}v\big\|_2^2
    =\int_{S_m}(\mu-4n|\lambda|)\dd\rho_v(\mu,\lambda)
    \le -m^{-1}\|v\|_2^2 .
  \]
  Thus $P(S_m)=0$ for every $m$. By countable additivity, $P$ vanishes
  on their union.
\end{proof}

\subsection{The heat semigroup and its kernel}\label{sec:heat}
For $A=-\cL$ on $L^2(\Hn)$, the spectral theorem defines
\[
  e^{\tau\cL}f=e^{-\tau A}f
  =\int_{\R_+} e^{-\tau\mu}\,E_A(\mathrm d\mu)f,
  \qquad \tau\ge0 .
\]
Here $\tau$ denotes heat time and $t$ is the central coordinate of $\Hn$.
At $\tau=0$ the spectral multiplier is $1$, so the semigroup starts
at the identity. Multiplication of the spectral multipliers gives
$e^{\tau\cL}e^{\sigma\cL}=e^{(\tau+\sigma)\cL}$ for $\tau,\sigma\ge0$.
Since $0\le e^{-\tau\mu}\le1$, we have
$\|e^{\tau\cL}f\|_2\le\|f\|_2$. Dominated convergence gives
$e^{\tau\cL}f\to f$ in $L^2$ as $\tau\downarrow0$.
Thus $(e^{\tau\cL})_{\tau\ge0}$ is a strongly continuous semigroup
of self-adjoint contractions.
For $\tau>0$, $u(\tau)=e^{\tau\cL}f$ solves $\partial_\tau u=\cL u$.
More generally, $\partial_\tau^j e^{\tau\cL}f=(-A)^je^{\tau\cL}f$ and
$\|\partial_\tau^j e^{\tau\cL}f\|_2\le C_j\tau^{-j}\|f\|_2$,
since $\sup_{\mu\ge0}\mu^je^{-\tau\mu}\le C_j\tau^{-j}$.

We denote the group identity $(z,t)=(0,0)$ by $0$. The heat kernel
$p_\tau$ is the
solution of $\partial_\tau p_\tau=\cL p_\tau$ with initial datum the Dirac
mass at $0$, in the sense that
for every $\phi\in C_0^\infty(\Hn)$,
\[
  \int_{\Hn}p_\tau(g)\phi(g)\dd g\longrightarrow\phi(0)
  \qquad\text{as }\tau\downarrow 0.
\]
Left invariance makes the kernel with pole at $h$ equal to $p_\tau(h^{-1}g)$.
Consequently the solution with initial datum $f$ is given by group convolution,
\[
  (e^{\tau\cL}f)(g)=(f*p_\tau)(g)
  =\int_{\Hn} f(h)p_\tau(h^{-1}g)\dd h ,
\]
where $\dd h$ is Haar measure. For $\tau>0$ the kernel is smooth and
strictly positive. It satisfies
\[
  \int_{\Hn}p_\tau(g)\dd g=1,\qquad
  p_\tau(g^{-1})=p_\tau(g),\qquad p_\tau*p_\sigma=p_{\tau+\sigma}
  \quad(\sigma>0).
\]
For the construction see Folland \cite[Thm.~3.1]{Fol75}, and for these
identities see Corni and Ferrari \cite[Thm.~2.12 and Eq.~(16)]{CF25}.

Write $d_{CC}$ for the Carnot--Carath\'eodory distance associated with the
horizontal frame \eqref{eq:frame}, and set $|g|=d_{CC}(0,g)$.
The group dilations $\delta_r(z,t)=(rz,r^2t)$, $r>0$, multiply horizontal
lengths by $r$, so $|\delta_r g|=r|g|$. Their Jacobian is $r^Q$, where
$Q=2n+2$ is the homogeneous dimension. There are constants $C,c>0$ such that
\begin{equation}\label{eq:gaussian}
  p_\tau(g)\le C\tau^{-Q/2}\exp\!\left(-c|g|^2/\tau\right),
  \qquad g\in\Hn,\quad \tau>0 .
\end{equation}
This Gaussian upper bound follows from \cite[Thm.~5.3]{BLU02}.

\begin{lemma}[Spatial analyticity of the heat flow]\label{lem:heat-analytic}
  For every $w\in L^2(\Hn)$ and every $\tau>0$, the function
  $e^{\tau\cL}w$ has a real-analytic representative on $\Hn$.
\end{lemma}

\begin{proof}
  Fix $\tau>0$ and put $\Delta_e=\cL+\partial_t^2$, an
  elliptic operator with polynomial coefficients. In the joint spectral
  variables of Lemma~\ref{lem:landau}, $A+D_t^2$ has multiplier
  $\mu+\lambda^2$ and agrees with $-\Delta_e$ on $C_0^\infty(\Hn)$.
  Testing against $C_0^\infty(\Hn)$ thus identifies its powers with
  the distributional iterates of $-\Delta_e$ on their spectral
  domains. On the support of $P$ we have
  $\lambda^2\le a\mu^2$, where $a=(4n)^{-2}$. For every integer $k\ge0$,
  the joint spectral theorem therefore gives
  \[
    \|\Delta_e^k e^{\tau\cL}w\|_2
    \le \sup_{\mu\ge0}(\mu+a\mu^2)^k e^{-\tau\mu}\,\|w\|_2 .
  \]
  To estimate the supremum, note that $e^x\ge x^m/m!$ for $x\ge0$
  and every integer $m\ge0$. Thus
  $\mu^m e^{-\tau\mu}\le m!\,\tau^{-m}$. Expanding the $k$th power
  and using $(k+j)!\le(2k)!$ for $0\le j\le k$, we obtain
  \[
    (\mu+a\mu^2)^k e^{-\tau\mu}
    \le \sum_{j=0}^k \binom{k}{j}a^j(k+j)!\,\tau^{-(k+j)}
    \le (2k)!\,(\tau^{-1}+a\tau^{-2})^k .
  \]
  Taking the supremum gives
  $\|\Delta_e^k e^{\tau\cL}w\|_2\le C_\tau^{k+1}(2k)!\,\|w\|_2$
  with $C_\tau=\max\{1,\tau^{-1}+a\tau^{-2}\}$.
  In particular
  $e^{\tau\cL}w\in\bigcap_k\operatorname{Dom}(\Delta_e^k)\subset
  C^\infty(\Hn)$ by elliptic regularity, and by
  the theorem of Kotake and Narasimhan \cite[Thm.~1]{KN62}, $e^{\tau\cL}w$ is
  real-analytic on $\Hn$.
\end{proof}

\subsection{Spectral powers of the sub-Laplacian}\label{sec:powers}
Ghosh, Salo and Uhlmann \cite{GSU20} define the fractional Laplacian
on $\R^d$ by the Euclidean Fourier transform $\mathcal F$, using
$\mathcal F((-\Delta)^s u)(\xi)=|\xi|^{2s}\mathcal F u(\xi)$.
On $\Hn$ the group Fourier transform is operator-valued, which makes
the analogous construction more involved. We therefore define $(-\cL)^s$
by the spectral theorem and derive its integral representation in terms
of the heat semigroup $e^{\tau\cL}$.

Let $E=E_A$ be the spectral measure of $A=-\cL$ on $L^2(\Hn)$. For a Borel set
$B\subset\R_+$, the projection $E(B)$ selects the part of a
function with spectrum in $B$. Put $\nu_u(B)=\|E(B)u\|_2^2$.
For $0<s<1$, the spectral theorem defines
\begin{equation}\label{eq:spectral-power}
  \begin{aligned}
    (-\cL)^s u=A^su
    &=\int_{\R_+}\mu^s\,E(\mathrm d\mu)u,\\
    \operatorname{Dom}(A^s)
    &=\left\{u\in L^2(\Hn):
    \int_{\R_+}\mu^{2s}\dd\nu_u(\mu)<\infty\right\}.
  \end{aligned}
\end{equation}
Indeed, the last integral is precisely $\|A^su\|_2^2$. The operator
is defined on the whole group before exterior data are prescribed on
$\Omega_e$.

For $\mu\ge0$, integration by parts gives the scalar identity
\[
  \int_0^\infty (1-e^{-\tau\mu})\frac{\dd\tau}{\tau^{1+s}}
  =\frac{\Gamma(1-s)}{s}\,\mu^s .
\]
Applying the spectral theorem and using $e^{-\tau A}=e^{\tau\cL}$ yields
\begin{equation}\label{eq:heat-power}
  A^su=c_s\int_0^\infty (u-e^{\tau\cL}u)\frac{\dd\tau}{\tau^{1+s}},
  \qquad c_s=\frac{s}{\Gamma(1-s)} .
\end{equation}
Corni and Ferrari \cite[Eq.~(17)]{CF25} give this formula on Carnot groups,
writing the integrand with $e^{-\tau A}u-u$ and coefficient $1/\Gamma(-s)=-c_s$.
For $u\in\operatorname{Dom}(A^s)$ the integrals over $[\eps,R]$ converge
in $L^2$ as $\eps\downarrow0$ and $R\uparrow\infty$, by dominated
convergence in \eqref{eq:spectral-power}.

By Kato's second representation theorem, the form domain of $A^s$ is
$H^s_\cL=\operatorname{Dom}(A^{s/2})$
\cite[Ch.~VI, \S1.1, pp.~308--309, and Thm.~2.23, p.~331]{Kato95}.
This is the inhomogeneous fractional Sobolev space $S^s_2(\Hn)$ of
Folland \cite[\S4, p.~186, Prop.~4.1]{Fol75}. In our notation,
\[
  H^s_\cL=S^s_2(\Hn)=\operatorname{Dom}\bigl((I-\cL)^{s/2}\bigr),
  \qquad
  \|u\|_{H^s_\cL}^2:=\|u\|_2^2+\|A^{s/2}u\|_2^2
  \asymp\|(I-\cL)^{s/2}u\|_2^2 .
\]
Indeed, the squared norms integrate $1+\mu^s$ and $(1+\mu)^s$,
respectively, against $\nu_u$, and these weights are comparable on
$\R_+$.

For $u,v\in H^s_\cL$ the weak action of $A^s$ is
\begin{equation}\label{eq:weak-heat-power}
  \langle A^su,v\rangle_{(H^s_\cL)^*,H^s_\cL}
  :=\langle A^{s/2}u,A^{s/2}v\rangle_{L^2}
  =c_s\int_0^\infty
  \langle (I-e^{\tau\cL})u,v\rangle_{L^2}
  \frac{\dd\tau}{\tau^{1+s}} .
\end{equation}
For $u=v$ the last equality follows by integrating the scalar heat
formula against $\nu_u$ and applying Tonelli's theorem. Polarization
gives the identity for $u,v\in H^s_\cL$. When $u\in\operatorname{Dom}(A^s)$,
the duality pairing agrees with the $L^2$ inner product of $A^su$ and $v$.

\section{The exterior problem}\label{sec:setting}

We use real-valued potentials, data and solutions in the exterior problem
and take the real $L^2$ inner product.

Let $\tilde H^s(\Omega)$ be
the closure of
$C_0^\infty(\Omega)$ in $H^s_\cL$. The next proposition is
straightforward from \cite[Theorem 4.16]{Fol75} and the classical
Euclidean Rellich--Kondrachov theorem.

\begin{proposition}\label{prop:fraccompact}
  The embedding $\tilde H^s(\Omega)\hookrightarrow L^2(\Omega)$ is compact.
\end{proposition}

For $q\in L^\infty(\Omega)$ put
\[
  B^s_q(u,v)=\big\langle(-\cL)^{s/2}u,(-\cL)^{s/2}v\big\rangle+\int_\Omega
  quv\dd x,\qquad u,v\in H^s_\cL .
\]

\begin{definition}\label{def:eigen}
  We say that \emph{$0$ is not a Dirichlet eigenvalue} of
  $(-\cL)^s+q$ if $u\in \tilde H^s(\Omega)$ and
  $B^s_q(u,\varphi)=0$ for all $\varphi\in \tilde H^s(\Omega)$ imply $u=0$.
\end{definition}

Since $B^s_q(u,u)+(\|q\|_\infty+1)\|u\|_{L^2}^2\ge\|u\|_{H^s_\cL}^2$,
the operator
$\tilde H^s(\Omega)\to \tilde H^s(\Omega)^*$ induced by
$B^s_q$ is a compact perturbation of an
isomorphism (Proposition~\ref{prop:fraccompact}), hence Fredholm of index
zero. If $0$ is not a Dirichlet
eigenvalue, it is invertible, and for every $f\in H^s_\cL$ there is a
unique $u_f\in H^s_\cL$ with
$u_f-f\in \tilde H^s(\Omega)$ and $B^s_q(u_f,\varphi)=0$ for all
$\varphi\in \tilde H^s(\Omega)$. The condition on $u_f-f$ specifies the
exterior datum even for a rough boundary.

If $q\ge0$, testing the homogeneous problem with $u$ gives $(-\cL)^{s/2}u=0$.
By the spectral theorem and Folland \cite[Prop.~3.9]{Fol75},
$\ker(-\cL)^{s/2}=\ker(-\cL)=\{0\}$ in $L^2(\Hn)$. Thus $u=0$,
as required in Definition~\ref{def:eigen}.

\begin{definition}
  If $0$ is not a Dirichlet eigenvalue of $(-\cL)^s+q$, the DN map is
  $\langle\Lambda^s_qf,g\rangle=B^s_q(u_f,g)$, $f,g\in H^s_\cL$.
\end{definition}

The pairing descends to $H^s_\cL/\tilde H^s(\Omega)$ in both arguments.
The class of $f$ determines $u_f$ by uniqueness, and the weak equation
gives $B^s_q(u_f,h)=0$ for $h\in \tilde H^s(\Omega)$. Thus
$\langle\Lambda^s_qf,g\rangle=B^s_q(u_f,u_g)$, which proves symmetry.
For $g\in C_0^\infty(\Omega_e)$ the potential term vanishes, so
$\Lambda^s_qf=(-\cL)^su_f$ on $\Omega_e$ in the distributional sense.

\begin{lemma}[Alessandrini identity]\label{lem:alessandrini}
  Let $0$ not be a Dirichlet eigenvalue of $(-\cL)^s+q_j$, $j=1,2$,
  and let $u^{(j)}_f$ be the solution
  for $q_j$ with exterior data $f$. Then for $f,g\in H^s_\cL$,
  \[
    \langle(\Lambda^s_{q_1}-\Lambda^s_{q_2})f,g\rangle=\int_\Omega(q_1-q_2)\,u^{(1)}_fu^{(2)}_g\dd
    x .
  \]
\end{lemma}

\begin{proof}
  $\langle\Lambda^s_{q_1}f,g\rangle=B^s_{q_1}(u^{(1)}_f,u^{(2)}_g)$
  and, by symmetry,
  $\langle\Lambda^s_{q_2}f,g\rangle=\langle\Lambda^s_{q_2}g,f\rangle=B^s_{q_2}(u^{(2)}_g,u^{(1)}_f)$.
  The difference is the
  right-hand side. This is the analogue of the identity of \cite{Ale88}.
\end{proof}

\section{Antilocality}\label{sec:antilocal}

Let $X$ be a space of distributions on a manifold $M$. An operator
$P\colon X\to\mathcal D'(M)$ is \emph{antilocal} on $X$ if, for every
$w\in X$ and every non-empty open set $W\subset M$,
\[
  w|_W=0 \quad\text{and}\quad (Pw)|_W=0
  \qquad\Longrightarrow\qquad w=0 \quad\text{on }M .
\]
Both restrictions are understood in the sense of distributions.
Segal and Goodman \cite{SG65} studied this property for fractional powers
of $m^2I-\Delta$. For the Euclidean fractional Laplacian $(-\Delta)^s$
with $0<s<1$, see Ghosh, Salo and Uhlmann \cite[Thm.~1.2]{GSU20}.

For $w\in H^s_\cL$, the condition $(-\cL)^sw=0$ on $W\subset\Hn$ means that
$\langle(-\cL)^{s/2}w,(-\cL)^{s/2}\psi\rangle=0$ for all $\psi\in
C_0^\infty(W)$.

\begin{theorem}[Antilocality]\label{thm:antilocal}
  Let $0<s<1$ and let $w\in H^s_\cL$ be real-valued. If $w$ and
  $(-\cL)^sw$ vanish on a non-empty open set $W\subset\Hn$, then
  $w=0$ on $\Hn$.
\end{theorem}

The result extends to complex-valued $w$ by taking real and imaginary parts
in \eqref{eq:weak-heat-power}, since the heat kernel is real.

\begin{lemma}\label{lem:heat-pairing}
  Let $0<s<1$ and $m\in C^\infty((0,\infty);\C)$. Suppose that for some
  $b>0$ and every integer $j\ge0$ there is a constant $C_j$ such that
  \[
    |m^{(j)}(\tau)|\le C_j e^{-b/\tau}\qquad(\tau>0).
  \]
  If
  \[
    \int_0^\infty m^{(k)}(\tau)\,\frac{\dd\tau}{\tau^{1+s}}=0
    \qquad\text{for every integer } k\ge0,
  \]
  then $m(\tau)=0$ for every $\tau>0$.
\end{lemma}

\begin{proof}
  This was essentially proved by Feizmohammadi, Ghosh, Krupchyk and
  Uhlmann \cite[proof of Thm.~1.1]{FGKU25}. We present a proof for completeness.
  Fix $k\ge0$. For $0\le\ell\le k$ set
  \[
    I_\ell=\int_0^\infty
    m^{(k-\ell)}(\tau)\tau^{-1-s-\ell}\dd\tau .
  \]
  Each integral converges absolutely. At zero the exponential
  $e^{-b/\tau}$ dominates every negative power of $\tau$, and at
  infinity $m^{(k-\ell)}$ is bounded and $1+s+\ell>1$.
  The same bounds make the boundary terms vanish at both endpoints.
  For $0\le\ell<k$ integration by parts gives
  $I_\ell=(1+s+\ell)I_{\ell+1}$. The assumed integral identity gives $I_0=0$.
  Hence, $I_k=0$.

  The substitution $r=1/\tau$ gives $\dd\tau=-r^{-2}\dd r$. Reversing
  the integration limits, we find
  \[
    0=I_k=\int_0^\infty m(1/r)r^{s+k-1}\dd r
    =\int_0^\infty g(r)r^k\dd r,
    \qquad g(r)=m(1/r)r^{s-1}.
  \]
  The bound on $m$ gives $|g(r)|\le C_0 r^{s-1}e^{-br}$. It follows that
  $G(\zeta)=\int_0^\infty g(r)e^{-i\zeta r}\dd r$ is holomorphic on
  $|\Im\zeta|<b$. Indeed, for $|\Im\zeta|\le c<b$ the $k$th derivative
  of the integrand is bounded by $C_0r^{s+k-1}e^{-(b-c)r}$, which is
  integrable since $s>0$. Hence
  $G^{(k)}(0)=(-i)^k\int_0^\infty g(r)r^k\dd r=0$ for every $k$.
  By the identity theorem, $G$ vanishes on the strip. Its restriction
  to $\R$ is the Fourier transform of the extension of $g$ by zero.
  Injectivity on $L^1(\R)$ gives $g=0$ almost everywhere. Since $g$
  is continuous on $(0,\infty)$, it vanishes there pointwise. Thus
  $m(\tau)=\tau^{s-1}g(1/\tau)=0$ for every $\tau>0$.
\end{proof}

\begin{proof}[Proof of Theorem~\ref{thm:antilocal}]
  Following the moment argument of \cite[proof of Thm.~1.1]{FGKU25}, we show
  that $m(\tau)=\langle e^{\tau\cL}w,\psi\rangle$ vanishes for every $\tau>0$
  and $\psi\in C_0^\infty(W)$. This gives $e^{\tau\cL}w=0$ on $W$.
  By Lemma~\ref{lem:heat-analytic} and connectedness, $e^{\tau\cL}w=0$ on
  $\Hn$. Letting $\tau\downarrow0$ in $L^2(\Hn)$ then gives $w=0$.
  Fix such a test function $\psi$ and set $m(0)=\langle w,\psi\rangle$.

  For $k\ge0$ put $\psi_k=\cL^k\psi\in C_0^\infty(W)$, since $\cL$ is local.
  By self-adjointness, $m(\tau)=\langle w,e^{\tau\cL}\psi\rangle$.
  Since $\psi$ is in the domain of every power of $\cL$, we can
  differentiate $e^{\tau\cL}\psi$ in $L^2$, taking right derivatives
  at $\tau=0$. Thus
  \[
    m^{(k)}(\tau)=\langle w,e^{\tau\cL}\psi_k\rangle
    =\langle e^{\tau\cL}w,\psi_k\rangle .
  \]
  The hypothesis $w=0$ on $W$ gives $m^{(k)}(0)=\langle w,\psi_k\rangle=0$.
  The hypothesis $(-\cL)^sw=0$ on $W$ gives
  $\langle(-\cL)^sw,\psi_k\rangle=0$ in the weak sense.
  Applying \eqref{eq:weak-heat-power} to $w$ and $\psi_k$, we obtain
  \[
    0=c_s\int_0^\infty
    \frac{m^{(k)}(0)-m^{(k)}(\tau)}{\tau^{1+s}}\,\dd\tau
    =-c_s\int_0^\infty \frac{m^{(k)}(\tau)}{\tau^{1+s}}\,\dd\tau .
  \]
  This integral converges absolutely for $0<s<1$. Indeed,
  $m^{(k)}(\tau)=O(\tau)$ at zero since $m^{(k+1)}$ is continuous there,
  and contractivity gives $|m^{(k)}(\tau)|\le\|w\|_2\|\psi_k\|_2$
  for all $\tau\ge0$.

  If $W=\Hn$ then $w=0$ by hypothesis, and if $\psi=0$ then $m=0$.
  Otherwise $\supp\psi$ is a compact subset of $W$, so
  $\delta=\dist(\supp\psi,\Hn\setminus W)>0$. To estimate
  $m^{(j)}(\tau)=\langle w*p_\tau,\psi_j\rangle$, consider the kernel
  $p_\tau(h^{-1}x)$ in this pairing. Only $x\in\supp\psi_j\subset\supp\psi$
  and $h\in\Hn\setminus W$ contribute, since $w=0$ almost everywhere
  on $W$. For these pairs, the Carnot--Carath\'eodory distance
  satisfies $|h^{-1}x|=d_{CC}(h,x)\ge\delta$. Thus, if
  $K_{\tau,\delta}(y)=\chi_{\{|y|\ge\delta\}}p_\tau(y)$, then
  \[
    |m^{(j)}(\tau)|
    =|\langle w*K_{\tau,\delta},\psi_j\rangle|
    \le \|w*K_{\tau,\delta}\|_2\|\psi_j\|_2
    \le \|w\|_2\|K_{\tau,\delta}\|_1\|\psi_j\|_2 ,
  \]
  by the Cauchy--Schwarz inequality and Young's convolution inequality.

  To bound $\|K_{\tau,\delta}\|_1$, use \eqref{eq:gaussian}
  and write the Gaussian function as a product of two equal factors. On
  $|y|\ge\delta$ one factor is at most $e^{-b/\tau}$, where
  $b=c\delta^2/2$. Therefore
  \[
    \|K_{\tau,\delta}\|_1
    \le C e^{-b/\tau}
    \int_{\Hn}\tau^{-Q/2}e^{-c|y|^2/(2\tau)}\dd y
    \le C' e^{-b/\tau}.
  \]
  Indeed, under $y=\delta_{\sqrt\tau}\xi$ we have
  $\dd y=\tau^{Q/2}\dd\xi$ and $|y|^2=\tau|\xi|^2$, so the integral
  equals $\int_{\Hn}e^{-c|\xi|^2/2}\dd\xi<\infty$.
  This is finite since the volume of a ball of radius $R$ grows as $R^Q$.
  We conclude that, for every $j\ge0$,
  \[
    |m^{(j)}(\tau)|\le C\|w\|_2\|\psi_j\|_2 e^{-b/\tau},
    \qquad \tau>0.
  \]
  This bound and the integral identities obtained from
  \eqref{eq:weak-heat-power} verify the two
  hypotheses of Lemma~\ref{lem:heat-pairing} for
  $m(\tau)=\langle e^{\tau\cL}w,\psi\rangle$. Consequently $m(\tau)=0$
  for every $\tau>0$, as required.
\end{proof}

\section{Runge approximation and the proof of
Theorem~\ref{thm:fractional}}\label{sec:proof}

\begin{theorem}[Runge approximation]\label{thm:runge}
  Let $0$ not be a Dirichlet eigenvalue for $(-\cL)^s+q$ and let
  $W\subset\Omega_e$ be open and non-empty.
  Then $\{u_f|_\Omega:f\in C_0^\infty(W)\}$ is dense in $L^2(\Omega)$.
\end{theorem}

\begin{proof}
  Let $v\in L^2(\Omega)$ be orthogonal to this set, and let
  $\phi\in \tilde H^s(\Omega)$ satisfy
  $B^s_q(\phi,\varphi)=\int_\Omega v\varphi$ for all
  $\varphi\in \tilde H^s(\Omega)$. For $f\in C_0^\infty(W)$ we have
  $u_f-f\in \tilde H^s(\Omega)$ and $f=0$ in $\Omega$, so
  \[
    0=\int_\Omega
    vu_f=B^s_q(\phi,u_f-f)=-B^s_q(\phi,f)=-\big\langle(-\cL)^{s/2}\phi,(-\cL)^{s/2}f\big\rangle
    .
  \]
  Thus $(-\cL)^s\phi=0$ on $W$. Also $\phi=0$ on $W$ since
  $W\cap\overline\Omega=\varnothing$. Theorem~\ref{thm:antilocal}
  gives $\phi=0$ on $\Hn$. Its weak equation now gives
  $\int_\Omega v\varphi=0$ for every $\varphi\in C_0^\infty(\Omega)$,
  so $v=0$.
\end{proof}

\begin{proof}[Proof of Theorem~\ref{thm:fractional}]
  For $f_1\in C_0^\infty(W_1)$ and $f_2\in C_0^\infty(W_2)$, the
  hypothesis and Lemma~\ref{lem:alessandrini}
  give $\int_\Omega(q_1-q_2)u^{(1)}_{f_1}u^{(2)}_{f_2}=0$. By
  Theorem~\ref{thm:runge} the functions
  $u^{(j)}_{f_j}|_\Omega$ range over dense subsets of $L^2(\Omega)$.
  Since $\big|\int_\Omega(q_1-q_2)ab\big|\le
  \|q_1-q_2\|_\infty\|a\|_2\|b\|_2$, the identity extends to every
  $a,b\in L^2(\Omega)$. Taking $a=q_1-q_2$ and $b$ the constant
  function one on the bounded set $\Omega$ gives
  $\|q_1-q_2\|_{L^2(\Omega)}^2=0$.
\end{proof}

\section*{Use of AI tools}
The author used ChatGPT to locate and check references, organize the
material, and edit the prose. The author takes responsibility for the
manuscript.

\raggedbottom

\end{document}